\documentclass[11pt,reqno]{amsart}
\usepackage[T1]{fontenc}
\usepackage[utf8]{inputenc}
\usepackage{lmodern}
\usepackage[a4paper,margin=25mm]{geometry}
\usepackage{mathtools,amssymb,array,booktabs}
\usepackage{tikz}
\usetikzlibrary{positioning,calc}
\IfFileExists{pgflibraryarrows.meta.code.tex}{%
  \usetikzlibrary{arrows.meta}
  \tikzset{orbit arrows/.style={>=Stealth}}
}{%
  \tikzset{orbit arrows/.style={>=stealth}}
}
\usepackage[numbers,square,comma,sort&compress]{natbib}
\usepackage{microtype}
\usepackage[colorlinks=true,linkcolor=blue,citecolor=blue,urlcolor=black,unicode=true]{hyperref}
\hypersetup{
 pdftitle={Coincidences of absolutely continuous invariant probability measures for generalised beta-transformations},
 pdfauthor={Yiming Ding, Shoucong Peng, Yun Sun},
 pdfkeywords={generalised beta-transformations; absolutely continuous invariant measures; endpoint orbits; matching}}
\numberwithin{equation}{section}
\allowdisplaybreaks[2]
\theoremstyle{plain}
\newtheorem{theorem}{Theorem}[section]
\newtheorem{proposition}[theorem]{Proposition}
\newtheorem{lemma}[theorem]{Lemma}
\newtheorem{corollary}[theorem]{Corollary}
\theoremstyle{definition}
\newtheorem{example}[theorem]{Example}
\newcommand{\Ind}{\mathbf1}
\newcommand{\dd}{\,\mathrm d}
\providecommand{\figalttext}[1]{}

\title[Coincidences of absolutely continuous invariant probability measures]{%
Coincidences of absolutely continuous invariant probability measures for generalised
\texorpdfstring{$\beta$}{beta}-transformations}
\author{Yiming Ding}
\address{School of Mathematics and Systems Science,
Wuhan University of Science and Technology,
Wuhan 430065, Hubei, People's Republic of China}
\email{dingym@wust.edu.cn}
\author{Shoucong Peng}
\address{School of Mathematics and Systems Science,
Wuhan University of Science and Technology,
Wuhan 430065, Hubei, People's Republic of China}
\email{pengshoucong@wust.edu.cn}
\thanks{Corresponding author: Shoucong Peng.}
\author{Yun Sun}
\address{Center for Mathematical Sciences, School of Mathematics and Statistics,
Wuhan University of Technology,
Wuhan 430070, Hubei, People's Republic of China}
\email{sunyun@whut.edu.cn}
\expandafter\providecommand\csname subjclassname@2020\endcsname{%
  \textup{2020} Mathematics Subject Classification}
\subjclass[2020]{Primary 37A05; Secondary 37E05, 11A63}
\keywords{generalised $\beta$-transformations; absolutely continuous invariant
measures; endpoint orbits; matching}
\date{}

\begin{document}
\begin{abstract}
We classify coincidences of absolutely continuous invariant
probability measures for the generalised $\beta$-transformations
$T_{\beta,\alpha}(x)=\{\beta x+\alpha\}$ on $[0,1)$, where
$\beta>1$ is non-integer, $\alpha\in[0,1)$,
and $\{\cdot\}$ denotes the fractional part.
In every non-trivial coincidence the common density has exactly two
non-zero jumps on the circle, positive at $\alpha$ and negative at $\{\beta+\alpha\}$
for each map. The measure thus determines the translation parameter $\alpha$. Each map
interchanges the two endpoint images, sends them to the same point,
or fixes them both. We parametrise each such coincidence class by its unique matching member. The slopes of any two distinct members differ by $1$ or $2$. All slopes in a non-trivial coincidence class are quadratic irrationals. A class has at most three members, and this bound is attained.
\end{abstract}
\maketitle

\section{Introduction}\label{sec:results}
For $\beta>1$ and $\alpha\in[0,1)$, consider the map
\begin{equation}\label{eq:map}
 T_{\beta,\alpha}(x)=\{\beta x+\alpha\},\qquad x\in I=[0,1),
\end{equation}
where $\{y\}=y-\lfloor y\rfloor$ denotes the fractional part of $y$.
We call $\beta$ the slope and $\alpha$ the translation parameter.
The map has a unique absolutely continuous invariant probability
measure, which we denote by $\mu_{\beta,\alpha}$
\cite{BruinCarminatiKalle2017}. We determine all pairs of parameters
with non-integer slopes for which
\[
 \mu_{\beta_1,\alpha_1}=\mu_{\beta_2,\alpha_2}.
\]

The maps in \eqref{eq:map} are called linear mod-one maps or generalised
$\beta$-transformations. When $\alpha=0$, they reduce to the classical
$\beta$-transformations \cite{Parry1960,Renyi1957}.
For the full two-parameter family, the invariant density is given by
Parry's endpoint-orbit formula \cite{Parry1964}, which is also the
increasing-branch case of G\'ora's general formula \cite{Gora2007}.
The dynamics of this family have also been described through the
support of the measure of maximal entropy \cite{Hofbauer1981},
lap counting and renormalisation \cite{FlattoLagarias1996}, typical
orbits \cite{FallerPfister2009}, and the finite-type property of
intermediate $\beta$-shifts \cite{LiSahlstenSamuel2016}.
For the invariant density, matching is particularly relevant: when
the two endpoint orbits agree at the same iterate, their subsequent
contributions to the endpoint formula cancel. Its dependence on the
translation parameter is studied in \cite{BruinCarminatiKalle2017}.
Matching holds for Lebesgue-almost every translation at the tribonacci
slope \cite{BruinKeszthelyi2022} and at multinacci slopes
\cite{DajaniHuang2026}.

Our question concerns exact equality of invariant measures across
different parameter pairs. For the classical family, Brown and Yin
\cite{BrownYin1999} obtained the coincidence classification, which
Huang and Wang \cite{HuangWang2025} subsequently revisited.
For non-integer slopes $1<\beta_1<\beta_2$, the classical
measures $\mu_{\beta_1,0}$ and $\mu_{\beta_2,0}$ coincide if and only if
\[
 \beta_2=\beta_1+1,\qquad \beta_1^2-q\beta_1-p=0,
 \qquad 1\le p\le q,\quad p,q\in\mathbb Z.
\]
For alternate base transformations with one real base and one integer
base, Dajani and Langeveld \cite{DajaniLangeveld2026} classify
coincidences of invariant measures. For the maps in \eqref{eq:map},
the density formula is a difference of two endpoint-orbit series.
When both orbits visit the same point, their contributions can cancel.
We recover the two endpoint images from the jumps that remain in a
non-trivial coincidence. For the two-parameter family, a slope gap of $2$
is possible, and three distinct maps can have the same measure.

Let $H$ be the right-continuous unnormalised density given by Parry's
endpoint formula \cite[Theorem~6]{Parry1964} in the form \eqref{eq:H}.
Its normalisation $h=H/\int_0^1 H(x)\dd x$ is the probability density
of $\mu_{\beta,\alpha}$. We write $d(z)=H(z)-H(z^-)$ for the jump on
the circle, with $H(0^-)=H(1^-)$.

For one system, write
\begin{equation}\label{eq:first}
 \alpha=T(0),\qquad \xi=\{\beta+\alpha\}.
\end{equation}
The two endpoint images are distinct whenever $\beta\notin\mathbb Z$.
On the circle they are the critical images of $0^+$ and $1^-$ in the
terminology of matching \cite{BruinCarminatiKalle2017}. When
$\beta+\alpha\in\mathbb Z$, the left-hand limit of $T$ at $1$ is $1$,
and we continue the orbit from $\xi=0$.
We distinguish three endpoint relations:
\[
\begin{array}{ccl}
 \mathrm S&\text{(swap)}&T(\alpha)=\xi,\quad T(\xi)=\alpha,\\
 \mathrm M&\text{(matching)}&T(\alpha)=T(\xi),\\
 \mathrm F&\text{(fixed)}&T(\alpha)=\alpha,\quad T(\xi)=\xi.
\end{array}
\]
Here type M denotes step-two matching for the representatives in
\eqref{eq:first}, meaning that the two endpoint orbits agree from
their second points onward (see \cite{BruinCarminatiKalle2017}
for the general matching condition).

Throughout the classification we restrict to non-integer slopes $\beta>1$.
Within this family, the parameter pairs giving the same measure form a
\emph{coincidence class}. Such a class is non-trivial if it contains at least two pairs.

\begin{theorem}\label{thm:structure}
Let $1<\beta_1\le\beta_2$ be non-integer and let
$\alpha_1,\alpha_2\in[0,1)$. The invariant measures are equal if and
only if the parameter pairs are identical, or
$\alpha_1=\alpha_2=\alpha$ and one of the following holds:
\begin{enumerate}
 \item $\beta_2=\beta_1+1$, and the systems have types S and M,
 respectively;
 \item $\beta_2=\beta_1+1$, and the systems have types M and F,
 respectively;
 \item $\beta_2=\beta_1+2$, and the systems have types S and F,
 respectively.
\end{enumerate}
In cases \textup{(i)}--\textup{(iii)}, $\beta_2>2$, and the common
density has exactly two jumps on the circle, a positive jump at $\alpha$
and a negative jump at $\xi=\{\beta_1+\alpha\}=\{\beta_2+\alpha\}$.
In case \textup{(iii)}, $\alpha+\xi=1$ and the intermediate map
$T_{\beta_1+1,\alpha}$ has type M and preserves the same measure.
Each non-trivial class has two or three members.
\end{theorem}

Every non-trivial class has a unique matching member.
Given its parameters, the two integrality conditions in
Theorem~\ref{thm:parameters} determine whether the swap and fixed members
are present, respectively. The following example attains the three-member bound.

\begin{example}\label{ex:triple}
Consider the matching slope $1+\sqrt2$, the larger root of $X^2-2X-1=0$
(corresponding to $q=2$ and $p=1$ in Theorem~\ref{thm:parameters}).
The resulting three-member class has
\[
 \beta_1=\sqrt2,\quad \beta_2=\sqrt2+1,\quad
 \beta_3=\sqrt2+2,\qquad
 \alpha=1-\frac1{\sqrt2},\quad \xi=\frac1{\sqrt2}.
\]
Writing $T_i=T_{\beta_i,\alpha}$, direct substitution gives
\[
\begin{aligned}
 T_1(\alpha)&=\xi,& T_1(\xi)&=\alpha,\\
 T_2(\alpha)&=0,& T_2(\xi)&=0,\\
 T_3(\alpha)&=\alpha,& T_3(\xi)&=\xi.
\end{aligned}
\]
The systems are therefore of types S, M and F. Their common
probability density is
\[
 h(x)=\frac{1+\sqrt2+\Ind_{[\alpha,\xi)}(x)}{2\sqrt2},
\]
where $\Ind_A$ denotes the indicator function of $A$.
The smallest
slope lies in $(1,2)$ and is not a Pisot number, since its other
algebraic conjugate is $-\sqrt2$.
\end{example}

The three slopes and the translation parameter in this example are all
quadratic irrationals.

\begin{corollary}\label{cor:arithmetic}
The parameter pairs belonging to non-trivial coincidence classes form
a countably infinite set. For each such pair $(\beta,\alpha)$, $\beta$
is a quadratic irrational, as is $\alpha$ whenever $\alpha\ne0$.
\end{corollary}

In particular, for each rational $\alpha\in(0,1)$, the invariant measure
determines the non-integer slope.
The restriction to non-integer slopes is essential here.
For each integer $\beta\geq2$, Lebesgue measure is invariant for
every $\alpha\in[0,1)$. For a non-integer slope, the Perron--Frobenius image
of the constant function $1$ is $N(x)/\beta$ almost everywhere, where
$N(x)$ counts inverse images and is integer-valued. Hence
$N(x)/\beta\ne1$ almost everywhere, so Lebesgue measure is not invariant.
An integer and a non-integer slope therefore cannot have the same
absolutely continuous invariant probability measure.

Section~\ref{sec:jumps} derives the balance equation for the jumps of $H$
and shows that the orbits of $\alpha$ and $\xi$ exhaust the positive and
negative jump sets, respectively, before their first exits, if any.
Section~\ref{sec:rigidity} shows that the
invariant measure determines $\alpha$ at each fixed non-integer slope.
When two maps with distinct slopes have the same invariant measure, their
common density has only finitely many jumps.
Section~\ref{sec:endpoint-recovery} recovers the ordered endpoint images,
determines the possible slope differences and shows that the endpoint images
are the only jump points. Section~\ref{sec:classification} classifies
the endpoint configurations and gives the corresponding parameters.

\section{Preliminaries}\label{sec:jumps}

Parry's formula reduces equality of invariant measures to pointwise
equality of the jumps of the unnormalised densities and gives a linear
balance equation for these jumps. For non-integer slopes, the sign of
each jump is determined by which endpoint orbit reaches it first. We use
the balance equation to bound the sum of the positive jumps and to
recover each of the two jump sets by following the corresponding endpoint
orbit for as long as the jumps retain their initial sign.

\subsection{The invariant density and its jumps}\label{subsec:densities}
For one system, put
\[
 a_n=T^{n-1}(\alpha),\qquad b_n=T^{n-1}(\xi),\qquad n\ge1.
\]
For two maps the first index denotes the system and the second the
iterate: $a_{i,n}=T_i^{n-1}(\alpha_i)$ and $b_{i,n}=T_i^{n-1}(\xi_i)$.
We omit the system index when discussing a single map.
All orbit points lie in $I=[0,1)$. In particular, if
$\beta+\alpha\in\mathbb Z$, we set $b_1=0$ and continue the orbit using
$T$ on $I$. The value $0$ represents the real left-hand limit $1$
on the circle.
For related density formulas, see the increasing-branch case of
\cite[Theorem~19]{Gora2007} and \cite[Theorem~1.1 and (1.4)]{DajaniHuang2026}.
With the endpoint convention above, Parry's formula
\cite[Theorem~6]{Parry1964} takes the following form:
\begin{equation}\label{eq:H}
\begin{gathered}
 H(x)=1+\sum_{n\ge1}\beta^{-n}
 \bigl(\Ind_{[0,b_n)}(x)-\Ind_{[0,a_n)}(x)\bigr),\\
 h=\frac H K,\qquad K=\int_0^1H(x)\dd x>0.
\end{gathered}
\end{equation}
Here $H$ is an unnormalised invariant density, and $h$ is the
corresponding probability density. Setting $b_1=\{\beta+\alpha\}=0$
when $\beta+\alpha\in\mathbb Z$ follows \cite[Theorem~6]{Parry1964}
(whereas, for $0<\alpha<1$, the increasing-branch case of
\cite[Theorem~19, (14)]{Gora2007} uses weights $\beta^{-n-1}$,
multiplying $H$ by $\beta^{-1}$). In this boundary case, $b_1=0$
and $b_{n+1}=a_n$ give
$H(x)=1-(1-\beta^{-1})\sum_{n\ge1}\beta^{-n}\Ind_{[0,a_n)}(x)$;
iterating the upper endpoint along the real left-hand branches
instead keeps it at $1$ and yields the series
$(1-\beta^{-1})^{-1}-\sum_{n\ge1}\beta^{-n}\Ind_{[0,a_n)}(x)
=H(x)/(1-\beta^{-1})$, which gives the same probability density $h$.

Combining all contributions at each point, define
\begin{equation}\label{eq:d}
\begin{gathered}
 d(z)=\sum_{\{n:a_n=z\}}\beta^{-n}
      -\sum_{\{n:b_n=z\}}\beta^{-n},\\
 J=\{z\in I:d(z)\ne0\},\qquad J^+=\{d>0\},\qquad J^-=\{d<0\}.
\end{gathered}
\end{equation}
Here $d(z)$ is the jump of $H$ at $z$ on the circle. Thus $J$ is the
jump set of $H$, and $J^+$ and $J^-$ are the sets where the jump is
positive and negative, respectively.

Parry \cite[p.~103]{Parry1964} observed that the endpoint density is
right-continuous. For the normalisation we use the argument of
Huang and Wang \cite[Proposition~2.4]{HuangWang2025}.

\begin{proposition}\label{prop:balance}
The function $H$ is right-continuous and of bounded variation, and
$H(1^-)=1$. For two systems,
\begin{equation}\label{eq:equivalence}
 \mu_1=\mu_2\quad\Longleftrightarrow\quad
 H_1=H_2\text{ everywhere on }I
 \quad\Longleftrightarrow\quad d_1=d_2.
\end{equation}
Moreover, $d$ is the unique absolutely summable solution of
\begin{equation}\label{eq:balance}
 \beta d(z)=\Ind_{\{z=\alpha\}}-\Ind_{\{z=\xi\}}
              +\sum_{T(y)=z}d(y),\qquad z\in I.
\end{equation}
\end{proposition}
\begin{proof}
The series \eqref{eq:H} converges uniformly, since its $n$th summand
is bounded in absolute value by $\beta^{-n}$. Its partial sums are
right-continuous, have variation at most $2/(\beta-1)$, and are
identically $1$ in a left neighbourhood of $1$. Uniform convergence
therefore gives right-continuity, bounded variation and $H(1^-)=1$.

If the two probability measures coincide, then
$H_1/K_1=H_2/K_2$ on a set of full Lebesgue measure. Taking a sequence in
this set tending to $1$ and using the endpoint limits gives $K_1=K_2$.
Consequently, $H_1=H_2$ almost everywhere, hence everywhere by
right-continuity. The converse follows by normalisation.

Since $\Ind_{[0,y)}(x)=1-\Ind_{\{y\le x\}}$ for all $x,y\in I$
(with $\Ind_{[0,0)}\equiv0$), the difference of indicators in the
$n$th summand of \eqref{eq:H} equals
$\Ind_{\{a_n\le x\}}-\Ind_{\{b_n\le x\}}$.
Absolute convergence therefore permits us to collect all contributions
at each point, giving
\begin{equation}\label{eq:jump-cdf}
 \sum_z|d(z)|\le\frac2{\beta-1},\qquad \sum_zd(z)=0,
 \qquad H(x)=1+\sum_{z\le x}d(z).
\end{equation}
In particular, $d(z)=H(z)-H(z^-)$ for $z>0$, whereas
$d(0)=H(0)-H(1^-)$. This proves the remaining equivalence in
\eqref{eq:equivalence}. It also shows that $H$ is a step function when
$J$ is finite.

For an absolutely summable function $f$ on $I$, write
$\|f\|_1=\sum_y|f(y)|$. Its non-zero set is at most countable, and each
point $y$ has exactly one image. Therefore
\begin{equation}\label{eq:contraction}
 \sum_z\left|\sum_{T(y)=z}f(y)\right|
 \le\sum_z\sum_{T(y)=z}|f(y)|=\sum_y|f(y)|.
\end{equation}
Reindexing the absolutely convergent endpoint series gives
\[
 \sum_{T(y)=z}d(y)
 =\sum_{n\ge1}\beta^{-n}
    \bigl(\Ind_{\{a_{n+1}=z\}}-\Ind_{\{b_{n+1}=z\}}\bigr)
 =\beta d(z)-\Ind_{\{z=\alpha\}}+\Ind_{\{z=\xi\}},
\]
which is \eqref{eq:balance}. If $f$ is the difference of two absolutely
summable solutions, then $\beta f(z)=\sum_{T(y)=z}f(y)$.
By \eqref{eq:contraction}, $\beta\|f\|_1\le\|f\|_1$.
Since $\beta>1$, we have $f=0$.
\end{proof}

Equivalently, \eqref{eq:balance} is the Perron--Frobenius jump
transport equation: interior jumps are transported with weight
$\beta^{-1}$ (including branch discontinuities, on the circle),
and the boundary contributions are $H(0)/\beta$ at $\alpha$ and
$-H(1^-)/\beta$ at $\xi$. Substituting $H(0)=1+d(0)$ and
$H(1^-)=1$ gives \eqref{eq:balance}.

\subsection{Endpoint orbits}\label{subsec:sources}
Assume that $\beta\notin\mathbb Z$. To determine the sign of $d(z)$ in
\eqref{eq:d}, we compare the first visits of the two endpoint orbits to $z$.

\begin{lemma}\label{lem:first-visit}
Let $\tau_a(z)$ and $\tau_b(z)$ be the first times at which the two
endpoint orbits visit $z$, respectively. Set the corresponding time equal
to $\infty$ if the orbit never visits $z$, and use the convention
$\beta^{-\infty}=0$. Then
\[
 d(z)=C_z\bigl(\beta^{-\tau_a(z)}-\beta^{-\tau_b(z)}\bigr),
 \qquad C_z=\sum_{\{k\ge0:T^kz=z\}}\beta^{-k}>0.
\]
In particular, $d(\alpha)>0>d(\xi)$; moreover, $J^+$ is contained in the
$a$-orbit and $J^-$ is contained in the $b$-orbit.
\end{lemma}
\begin{proof}
If an endpoint orbit first reaches $z$ at time $m$, its subsequent visits
occur exactly at times $m+k$ with $T^kz=z$. Its total contribution is
therefore $\beta^{-m}C_z$. Subtracting the two contributions proves the
formula. Since $\alpha\ne\xi$, each endpoint image occurs at time
$1$ in its own orbit and cannot occur at time $1$ in the other orbit.
Their jumps are therefore strictly positive and strictly negative,
respectively.
\end{proof}

By \eqref{eq:jump-cdf} and Lemma~\ref{lem:first-visit}, we may set
\[
 \mathcal M=\sum_{z\in J^+}d(z)=-\sum_{z\in J^-}d(z)>0.
\]
Then $\sum_{z\in J}|d(z)|=2\mathcal M$.

\begin{lemma}\label{lem:mass}
Let $\beta>1$ be non-integer. For either $S=J^+$ or $S=J^-$,
\begin{equation}\label{eq:defect}
 1-(\beta-1)\mathcal M
 =\sum_{y\in S,\,T(y)\notin S}|d(y)|
  +\sum_{y\in J\setminus S,\,T(y)\in S}|d(y)|.
\end{equation}
Consequently, $\mathcal M\le 1/(\beta-1)$. Moreover,
\begin{equation}\label{eq:mass-bound}
 \mathcal M=\frac1{\beta-1}\quad\Longleftrightarrow\quad
 T(J^+)\subseteq J^+\ \text{and}\ T(J^-)\subseteq J^-.
\end{equation}
At the two endpoint images,
\begin{equation}\label{eq:source-bound}
 \min\{d(\alpha),|d(\xi)|\}\ge(1-\beta^{-1})\mathcal M.
\end{equation}
\end{lemma}
\begin{proof}
Multiply \eqref{eq:balance} by the sign of $d$ on $S$ and sum over $S$.
The endpoint terms sum to $1$. The preimages in $S$ contribute
$\mathcal M$ minus the first sum in \eqref{eq:defect}, and the
preimages in $J\setminus S$ contribute the negative of the second sum.
Rearranging gives \eqref{eq:defect}. Both sums are non-negative.
At equality in the bound for $\mathcal M$, the first sum vanishes for
each choice of $S$. Since $|d|>0$ on $J$, both sets are forward invariant.
Conversely, if both sets are forward invariant, both sums vanish.

Let $s=\alpha$ for $S=J^+$ and $s=\xi$ for $S=J^-$. Summing instead
over $S\setminus\{s\}$ removes the endpoint term. The preimages in $S$
contribute at most $\mathcal M$, and the remaining terms are non-positive.
Thus $\beta(\mathcal M-|d(s)|)\le\mathcal M$, which gives
\eqref{eq:source-bound} for both choices of $S$.
\end{proof}

\subsection{Orbit structure of the jump sets}\label{subsec:sign-orbits}
Fix a map $T$ with non-integer slope $\beta>1$. For $S=J^+$ take
$s=\alpha$, and for $S=J^-$ take $s=\xi$. Follow the orbit of $s$ up
to its first exit from $S$, if one occurs. List the points visited in
$S$ in order of first occurrence as $x_1=s,x_2,\ldots$.

\begin{lemma}\label{lem:reachability}
The listed points exhaust $S$. In particular, at most one point of $S$
has its image outside $S$.
\end{lemma}
\begin{proof}
Let $A$ be the set of unlisted points in $S$. If $y\in S$ and $T(y)\in A$,
then $y\in A$, since the successor of a listed point is listed whenever
it lies in $S$. Neither endpoint image belongs to $A$. Multiply
\eqref{eq:balance} by the sign of $d$ on $S$ and sum over $A$.
By \eqref{eq:jump-cdf} and \eqref{eq:contraction}, all sums converge
absolutely. Dropping the non-positive contributions gives
\[
 \beta\sum_{z\in A}|d(z)|\le\sum_{y\in A}|d(y)|.
\]
Since $\beta>1$ and $|d|>0$ on $S$, we have $A=\varnothing$.
If the orbit leaves $S$, only the last point before its first exit
maps outside $S$.
\end{proof}

The orbit either leaves $S$, stays in $S$ without repetition, or closes
with $T(x_m)=x_\ell$ for some $1\le\ell\le m$. In the last two cases
$T(S)\subseteq S$. If $\ell=1$, the cycle contains $s$. If $\ell>1$,
the preperiod is $x_1,\ldots,x_{\ell-1}$, and the cycle entry $x_\ell$
is the only point with two distinct predecessors in $S$, namely
$x_{\ell-1}$ and $x_m$.

If the orbit leaves $S$ or stays in $S$ without repetition, $s$ has no
predecessor in $S$, and $x_j$ is the only predecessor in $S$ of $x_{j+1}$.
For the initial point and each successive pair, the opposite-sign
terms in \eqref{eq:balance} give the bounds
\begin{equation}\label{eq:escaping-height}
 |d(s)|\le\beta^{-1}
 \qquad\text{and}\qquad
 0<\beta|d(x_{j+1})|\le |d(x_j)|.
\end{equation}
If no point of $J\setminus S$ maps into $S$, equality holds in both
upper bounds and $|d(x_j)|=\beta^{-j}$ for every listed index.

\section{Maps with the same invariant density}\label{sec:rigidity}
We first show that, at a fixed non-integer slope, the invariant measure
determines the translation. We then compare maps with distinct slopes
and a common invariant measure. Their common jump set is finite, and
only certain combinations of endpoint orbits can occur.

\subsection{A fixed slope}\label{subsec:fixed}

\begin{proposition}\label{prop:fixed}
For every non-integer $\beta>1$, the equality
$\mu_{\beta,\alpha_1}=\mu_{\beta,\alpha_2}$ implies $\alpha_1=\alpha_2$.
\end{proposition}
\begin{proof}
Write $\mu$ for the common measure and $T_i=T_{\beta,\alpha_i}$ for the two maps.
Let $\rho_\theta(x)=\{x+\theta\}$, where $\theta=\{\alpha_2-\alpha_1\}$.
Since $T_2=\rho_\theta\circ T_1$ and both maps preserve $\mu$, we have
$(\rho_\theta)_*\mu=\mu$. Thus $h\circ\rho_\theta=h$ almost everywhere.
The same holds for $H=Kh$, and right-continuity of its periodic extension
gives equality everywhere. Taking jumps yields
\begin{equation}\label{eq:rotation-jumps}
 d(\rho_\theta z)=d(z),\qquad z\in I.
\end{equation}
Suppose $\theta\ne0$. Write $T=T_1$ and $\alpha=\alpha_1$. By
summability, the positive jumps attain a maximum $B>0$ on a finite
non-empty set $E$. For every $z\in E\setminus\{\alpha\}$, the balance
equation gives
\[
 \sum_{y\in J^+,\,T(y)=z}d(y)\ge\beta B>B.
\]
Thus $z$ has at least two distinct predecessors in $J^+$. By
\eqref{eq:rotation-jumps}, $E$ is invariant under $\rho_\theta$, which
has no fixed point, so $E$ contains at least two points.

By Lemma~\ref{lem:reachability}, the orbit from $\alpha$ traverses
all of $J^+$ up to its first exit, if one occurs. A point with two
predecessors in $J^+$ can occur only at the entry to a cycle with a
non-empty preperiod. Hence $J^+$ consists of a preperiod
$a_1=\alpha,\ldots,a_m$ followed by a cycle $a_{m+1},\ldots,a_{m+p}$,
and every $z\in E\setminus\{\alpha\}$ equals $a_{m+1}$. It follows
that $E=\{\alpha,a_{m+1}\}$. The rotation exchanges these two points,
so $\theta=1/2$.

Within each of the two lists, the only predecessor of $a_j$ in $J^+$
is $a_{j-1}$ for $2\le j\le m$ and $m+2\le j\le m+p$.
The balance equation gives $0<\beta d(a_j)\le d(a_{j-1})$ at these
indices. Thus the jumps decrease strictly along each list. The
half-turn pairs each point with a distinct point of equal jump, which
must belong to the other list. The lists therefore agree in length
and in decreasing order of jump, giving
\[
 p=m,\qquad a_{m+j}=\rho_{1/2}(a_j),\qquad 1\le j\le m.
\]

Put $z_*=a_{m+1}$, so $z_*-\alpha=\pm1/2$. The affine branch
formula gives
\[
 \beta(z_*-\alpha)-\bigl(T(z_*)-T(\alpha)\bigr)\in\mathbb Z.
\]
If $m\ge2$, the pairing at $j=2$ gives $T(z_*)-T(\alpha)=\pm1/2$,
so $\beta$ is an odd integer. If $m=1$, then $p=1$ and
$T(\alpha)=z_*=T(z_*)$, so $\beta$ is an even integer.
Both conclusions contradict the hypothesis. Thus $\theta=0$ and
$\alpha_1=\alpha_2$.
\end{proof}

\subsection{Finiteness of the jump set}\label{subsec:finite}
From here through Section~\ref{sec:endpoint-recovery}, consider two
distinct parameter pairs with non-integer slopes and a common invariant
measure. By Proposition~\ref{prop:fixed}, we may order the slopes as
$1<\beta_1<\beta_2$.
By Proposition~\ref{prop:balance}, the two maps have the same $H$ and
$d$. We use $J,J^+,J^-$ for their jump sets.

\begin{lemma}\label{lem:common-path}
Let $S$ be either $J^+$ or $J^-$.
If for each map the corresponding endpoint orbit leaves $S$ or stays
in $S$ without repetition, then $S$ is a singleton.
\end{lemma}
\begin{proof}
For $i=1,2$, let $s_i$ be the endpoint image of $T_i$ in $S$.
By Lemma~\ref{lem:reachability} and \eqref{eq:escaping-height}, both
maps visit all of $S$ in strictly decreasing order of $|d|$.
Thus $s_1=s_2$, since each uniquely maximises $|d|$ on $S$. After any finite
number of visits, the next point, if present, uniquely maximises $|d|$
among the remaining points. Thus the two
orders agree, even when $S$ is infinite.

Write $x_1,x_2,\ldots$ for the points of $S$ in this order and set
\[
 Q_i(x)=\sum_{y\in J\setminus S,\,T_i(y)=x}|d(y)|,\qquad x\in S.
\]
The endpoint term occurs only at $x_1$, and each subsequent point
$x_j$ has the unique same-sign predecessor $x_{j-1}$ under both maps.
After multiplication by the sign of $d$ on $S$, the balance equations read
\[
 \beta_i|d(x_1)|=1-Q_i(x_1),\qquad
 \beta_i|d(x_j)|=|d(x_{j-1})|-Q_i(x_j)\quad(j\ge2).
\]
Subtracting the equation for $T_1$ from that for $T_2$ at $x$ gives
\[
 Q_1(x)-Q_2(x)=(\beta_2-\beta_1)|d(x)|>0,\qquad x\in S.
\]
Thus every point of $S$ receives an opposite-sign contribution under
$T_1$. By Lemma~\ref{lem:reachability}, at most one point can leave the
other jump set under $T_1$, and that point has only one image.
Since $s_1\in S$, it follows that $S$ is a singleton.
\end{proof}

\begin{proposition}\label{prop:finite}
If two systems with distinct slopes have the same invariant measure,
their common jump set $J$ is finite.
\end{proposition}
\begin{proof}
If $J$ were infinite, at least one of $J^+$ and $J^-$ would be
infinite. By Lemma~\ref{lem:reachability}, the corresponding orbit
would stay in this set without repetition for both maps, contrary to
Lemma~\ref{lem:common-path}.
\end{proof}

By Proposition~\ref{prop:finite}, $J$ is finite. Unless otherwise stated, we index points
along the $T_1$-orbit when comparing the two maps.

\subsection{Forward invariance of the jump sets}\label{subsec:configurations}
For each $T_i$ and each $S\in\{J^+,J^-\}$, either $T_i(S)\subseteq S$
or the orbit of the corresponding endpoint image leaves $S$. This gives
sixteen formal combinations. Lemma~\ref{lem:mass} gives
\begin{equation}\label{eq:smaller-not-invariant}
 \mathcal M\le\frac1{\beta_2-1}<\frac1{\beta_1-1}.
\end{equation}
If $T_1$ preserved both $J^+$ and $J^-$,
\eqref{eq:mass-bound} would give
$\mathcal M=(\beta_1-1)^{-1}$. Thus $T_1$ cannot preserve both sets,
excluding four combinations.

To exclude four more combinations, suppose $T_1(J^+)\subseteq J^+$.
By \eqref{eq:smaller-not-invariant}, the $T_1$-orbit of $\xi_1$ leaves
$J^-$. No point of $J^+$ maps into $J^-$ under $T_1$, so
equality in \eqref{eq:escaping-height} gives $\max_{J^-}|d|=\beta_1^{-1}$. If the
$T_2$-orbit of $\xi_2$ also left $J^-$, the same bound would give
$\max_{J^-}|d|\le\beta_2^{-1}<\beta_1^{-1}$. Thus
\begin{equation}\label{eq:cross-invariance}
 T_1(J^+)\subseteq J^+\ \Longrightarrow\ T_2(J^-)\subseteq J^-.
\end{equation}
Exchanging $J^+$ and $J^-$ shows that $T_1(J^-)\subseteq J^-$ implies
$T_2(J^+)\subseteq J^+$.

This excludes eight combinations. We next rule out the two in which
each map preserves just one of $J^+,J^-$ and they preserve different sets.

\begin{lemma}\label{lem:crossed-invariance}
Let $S$ and $S'$ be $J^+$ and $J^-$, in either order.
If $T_1(S')\subseteq S'$ and $T_2(S)\subseteq S$, then
$T_1(S)\subseteq S$ or $T_2(S')\subseteq S'$.
\end{lemma}
\begin{proof}
Suppose that neither inclusion in the conclusion holds, and put
$r=\#S$ and $k=\#S'$. Under $T_1$, no point of $S'$ maps into $S$.
By equality in \eqref{eq:escaping-height}, the successive values of $|d|$ along
the $T_1$-orbit in $S$ are $\beta_1^{-1},\ldots,\beta_1^{-r}$.
Similarly, no point of $S$ maps into $S'$ under $T_2$, so the values
along the $T_2$-orbit in $S'$ are $\beta_2^{-1},\ldots,\beta_2^{-k}$.

Let $s_i'$ denote the endpoint image of $T_i$ in $S'$. Then
$|d(s_1')|=\beta_2^{-t}$ for some $1\le t\le k$.
The balance equation there, multiplied by the sign of the jumps on $S'$,
shows that the opposite-sign contribution has magnitude at least
$1-\beta_1\beta_2^{-t}$, since the same-sign terms then have
non-negative sum. Moreover,
\[
 1-\beta_1\beta_2^{-t}\ge1-\frac{\beta_1}{\beta_2}>0.
\]
The unique $T_1$-edge leaving $S$ must therefore end at $s_1'$.
Every $x\in S'\setminus\{s_1'\}$ receives no opposite-sign contribution
under $T_1$. Since $d(x)\ne0$, it has at least one $T_1$-predecessor in $S'$.
If $|d(x)|=\beta_2^{-j}$ and $x$ had exactly one such predecessor $y$,
with $|d(y)|=\beta_2^{-i}$, its balance equation would be
\[
 \beta_1\beta_2^{-j}=\beta_2^{-i},
 \qquad \beta_1=\beta_2^{j-i}.
\]
Since $\beta_1>1$, the integer $j-i$ would be positive, giving
$\beta_1\ge\beta_2$, a contradiction.
Each $x\in S'\setminus\{s_1'\}$ therefore has at least
two distinct $T_1$-predecessors in $S'$.
Since $T_1(S')\subseteq S'$, each of the $k$ points of $S'$ is counted
once among the predecessors of points of $S'$. Hence
\[
 2(k-1)\le\sum_{z\in S'}\#\{y\in S':T_1(y)=z\}=k,
\]
which gives $k\le2$.

Summing $|d|$ over $S$ and over $S'$ gives
\[
 \sum_{j=1}^r\beta_1^{-j}
 =\mathcal M=\sum_{j=1}^k\beta_2^{-j}.
\]
If $r\ge k$, the left side would be strictly greater.
Thus $r<k$, which forces $r=1$ and $k=2$. In particular,
\begin{equation}\label{eq:crossed-mass}
 \frac1{\beta_1}=\mathcal M=\frac1{\beta_2}+\frac1{\beta_2^2}.
\end{equation}

Since $k=2$, write $S'=\{s_1',u\}$. The point $u$ has two distinct
$T_1$-predecessors in $S'$, so $T_1(s_1')=T_1(u)=u$. The contributions
from $S'$ at $u$ have total magnitude $\mathcal M$, and no point of $S$
maps to $u$. Hence $|d(u)|=\mathcal M/\beta_1=\beta_1^{-2}$.
This must be either $\beta_2^{-1}$ or $\beta_2^{-2}$.
The equality $\beta_1^{-2}=\beta_2^{-2}$ would give
$\beta_1=\beta_2$, which is impossible. Therefore
$\beta_1^{-2}=\beta_2^{-1}$, and $\beta_2=\beta_1^2$.
Since $|d(u)|=\beta_2^{-1}$, we have $u=s_2'$ and
$|d(s_1')|=\beta_2^{-2}$.
Substituting $\beta_2=\beta_1^2$ into \eqref{eq:crossed-mass}
gives $\beta_1^{-1}=\beta_1^{-2}+\beta_1^{-4}$.
Multiplication by $\beta_1^4$ yields $\beta_1^3-\beta_1^2=1$,
and hence
\[
 \beta_2-\beta_1=\beta_1(\beta_1-1)=\frac1{\beta_1}\in(0,1).
\]
This also implies $\beta_1<2$.

Write $S=\{z\}$. Then $T_2(z)=z$, while $T_1(z)=s_1'$. If $S=J^+$, then
$\alpha_1=\alpha_2=z$ and $T_1(z)=\xi_1$; if $S=J^-$, then
$\xi_1=\xi_2=z$ and $T_1(z)=\alpha_1$.
Substitution into $T_i(x)=\{\beta_i x+\alpha_i\}$ and
$\xi_i=\{\beta_i+\alpha_i\}$ therefore gives, with $w=z$ in
the first case and $w=1-z$ in the second,
\[
 \beta_2w\in\mathbb Z,\qquad \beta_1(1-w)\in\mathbb Z.
\]
If $z=0$, the second relation in the first case forces $\beta_1$
to be an integer, and the first relation in the second case
forces $\beta_2$ to be an integer. Thus $0<z<1$ and $0<w<1$.
Since $\beta_1<2$, the positive integer $\beta_1(1-w)$ equals $1$.
Using $\beta_2=\beta_1^2$, we obtain
$\beta_2w=\beta_2-\beta_2/\beta_1=\beta_2-\beta_1\in(0,1)$,
contrary to integrality.
\end{proof}

Table~\ref{tab:recovery-cases} groups the remaining configurations by
the number of sets among $J^+$ and $J^-$ preserved by $T_2$. This
number is zero, one and two in Cases 1, 2 and 3, respectively.

\begin{table}[!htbp]
\caption{Orbit configurations of the two maps.}
\label{tab:recovery-cases}
\centering\small
\renewcommand{\arraystretch}{1.18}
\setlength{\tabcolsep}{3pt}
\begin{tabular}{@{}>{\raggedright\arraybackslash}p{.12\linewidth}*{4}{>{\raggedright\arraybackslash}p{.205\linewidth}}@{}}
\toprule
$T_2\backslash T_1$ & (E,E) & (E,I) & (I,E) & (I,I)\\\midrule
(E,E) & Case 1 & Excluded by \eqref{eq:cross-invariance}
 & Excluded by \eqref{eq:cross-invariance}
 & Excluded by \eqref{eq:smaller-not-invariant}\\[3pt]
(E,I) & Case 2 & Excluded by \eqref{eq:cross-invariance}
 & Excluded by Lemma~\ref{lem:crossed-invariance}
 & Excluded by \eqref{eq:smaller-not-invariant}\\[3pt]
(I,E) & Case 2 & Excluded by Lemma~\ref{lem:crossed-invariance}
 & Excluded by \eqref{eq:cross-invariance}
 & Excluded by \eqref{eq:smaller-not-invariant}\\[3pt]
(I,I) & Cases 3(b), 3(c) & Case 3(a) & Case 3(a)
 & Excluded by \eqref{eq:smaller-not-invariant}\\\bottomrule
\end{tabular}
\par\smallskip
\begin{minipage}{\linewidth}
\footnotesize
Rows correspond to $T_2$ and columns to $T_1$. In each pair, the
entries refer to $J^+$ and $J^-$ in that order. E means that the
endpoint orbit leaves the set, and I means that the set is forward
invariant. In Case 3(a), $T_1$ preserves exactly one of the two sets.
In Cases 3(b) and 3(c), both $T_1$-orbits leave their respective sets.
At the first exit, at least one orbit lands outside $J$ in 3(b),
whereas each lands in the opposite set in 3(c).
The cases are treated in the proof of Proposition~\ref{prop:recovery}.
\end{minipage}
\end{table}

\section{Recovering the endpoint images}\label{sec:endpoint-recovery}

We show that the common jumps determine the two endpoint images.
Once the endpoint images agree, subtracting the balance equations
bounds the difference between the slopes. We then prove that the
endpoint images are the only jump points.

\begin{proposition}\label{prop:recovery}
Let $1<\beta_1<\beta_2$ be non-integers, and suppose that
$\mu_{\beta_1,\alpha_1}=\mu_{\beta_2,\alpha_2}$. Then
\[
 \alpha_1=\alpha_2,\qquad \xi_1=\xi_2.
\]
\end{proposition}

We prove Proposition~\ref{prop:recovery} in Section~\ref{subsec:recovery-proof}
by considering the configurations listed in Table~\ref{tab:recovery-cases}.
In Cases~2, 3(a) and 3(b), we use Lemma~\ref{lem:local-pure}
to show that the relevant jump set is a singleton. In Case~3(c),
Lemma~\ref{lem:terminal-height} gives a lower bound on the larger slope
that lets us identify each endpoint image by its jump height.

\subsection{Local balance on a single sign set}\label{subsec:single-set}
We first consider a single map $T$ for which $J^+$ or $J^-$ is a singleton.

\begin{lemma}\label{lem:singleton}
Suppose that $J^-=\{\xi\}$ and $T(\xi)\ne\xi$.
Then either $T(\xi)=\alpha$, or
\[
 J^+=\{\alpha\},\qquad T(\alpha)=T(\xi)\notin J.
\]
In particular, $T(\xi)=\alpha$ whenever $\#J^+\ge2$ or
$T(J^+)\subseteq J^+\cup\{\xi\}$.
The corresponding statement for $J^+=\{\alpha\}$ is obtained
by interchanging $(J^+,\alpha)$ and $(J^-,\xi)$.
\end{lemma}
\begin{proof}
Put $z=T(\xi)$, and note that $d(\xi)=-\mathcal M$.
If $z\in J^+\setminus\{\alpha\}$, the balance equation gives
\[
 \beta d(z)=\sum_{y\in J^+,\,T(y)=z}d(y)-\mathcal M
 \le0,
\]
contrary to $d(z)>0$. Since $z\ne\xi$, either $z=\alpha$ or
$z\notin J$. In the latter case, the balance equation at $z$ gives
\[
 \sum_{y\in J^+,\,T(y)=z}d(y)=\mathcal M.
\]
Since $\mathcal M=\sum_{y\in J^+}d(y)$ and each summand is positive,
every point of $J^+$ maps to $z$. Any point of
$J^+\setminus\{\alpha\}$ would then have neither an endpoint term nor
a non-zero preimage contribution, contradicting its balance equation. Thus
$J^+=\{\alpha\}$ and $T(\alpha)=z=T(\xi)\notin J$.
Either additional hypothesis in the statement excludes this second
alternative. Replacing $d$ by $-d$ and interchanging $\alpha$ and
$\xi$ proves the assertion when $J^+=\{\alpha\}$.
\end{proof}

Let $S$ be either $J^+$ or $J^-$, with corresponding endpoint image $s$. If no point of $J\setminus S$ maps into
$S\setminus\{s\}$, set
\[
 c_0=1-\sum_{y\in J\setminus S,\,T(y)=s}|d(y)|.
\]
After multiplying the balance equation by the sign of the jumps on
$S$, it takes the form \eqref{eq:invariant-local} below. When $S$ is
forward invariant under $T$, summation gives
$c_0=(\beta-1)\sum_{z\in S}|d(z)|>0$. If no point of $J\setminus S$ maps into $S$, then $c_0=1$.
When $J\setminus S$ is a singleton that both maps send to their
respective endpoint images in $S$, both coefficients equal $1-\mathcal M$.

\begin{lemma}\label{lem:invariant-heights}
Let $S$ be either $J^+$ or $J^-$, finite and forward invariant under $T$.
List its points in orbit order as $x_1=s,\ldots,x_m$, with $T(x_m)=x_\ell$.
Assume that, for some $c_0>0$,
\begin{equation}\label{eq:invariant-local}
 \beta|d(z)|=c_0\Ind_{\{z=s\}}
   +\sum_{y\in S,\,T(y)=z}|d(y)|,
 \qquad z\in S.
\end{equation}
Then
\[
 \normalcolor
 |d(x_j)|=
 \begin{cases}
 c_0\beta^{-j}, & 1\le j<\ell,\\[5pt]
 \dfrac{c_0\beta^{-j}}{1-\beta^{-(m-\ell+1)}}, & \ell\le j\le m.
 \end{cases}
\]
The only possible maximisers of $|d|$ on $S$ are $s$ and $x_\ell$.
\end{lemma}
\begin{proof}
The unique solution of \eqref{eq:invariant-local}, by the same
contraction argument as in Proposition~\ref{prop:balance}, is
\[
 |d(z)|=c_0\sum_{n\ge1}\beta^{-n}\Ind_{\{T^{n-1}(s)=z\}}.
\]
For $j<\ell$, $x_j$ is visited only at time $j$; for $j\ge\ell$,
its visit times are $j+r(m-\ell+1)$, $r\ge0$. Summing the series
gives the stated values, which decrease strictly along each segment.
\end{proof}

If a point of $J\setminus S$ maps into $S\setminus\{s\}$, its contribution
adds a negative term to the recurrence for $|d|$.

We return to the two maps with slopes $1<\beta_1<\beta_2$ and common
jump function $d$. We use the comparison of the two largest values of
$|d|$ on $S$ as in the proof of \cite[Theorem~1.1]{HuangWang2025}.

\begin{lemma}\label{lem:local-pure}
For $S=J^+$ put $s_i=\alpha_i$, and for $S=J^-$ put $s_i=\xi_i$.
Suppose that, for a common constant $c_0>0$,
\begin{equation}\label{eq:local-balance}
 \beta_i|d(z)|=c_0\Ind_{\{z=s_i\}}
       +\sum_{y\in S,\,T_i(y)=z}|d(y)|,
 \qquad z\in S,\quad i=1,2.
\end{equation}
If the $T_1$-orbit of $s_1$ leaves $S$ and
$T_2(S)\subseteq S$, then
\[
 \#S=1,\qquad \beta_2=\beta_1+1.
\]
\end{lemma}
\begin{proof}
List $S=\{x_1,\ldots,x_k\}$ in $T_1$-orbit order, with $x_1=s_1$.
For $k\ge2$ we first show that the values of $|d|$ force a single
candidate for the $T_2$-orbit, with $\beta_2=\beta_1^2$ and
$\beta_1^{k+1}=\beta_1+1$. We then use the affine branches of
$T_1$ and $T_2$ to exclude this candidate.
On $J^+$ we have $x_j=a_{1,j}$, and on $J^-$ we have $x_j=b_{1,j}$.
By \eqref{eq:local-balance},
\[
 |d(x_j)|=c_0\beta_1^{-j},\qquad 1\le j\le k.
\]
Summing the $T_2$-equation over $S$ and cancelling $c_0$ gives
\begin{equation}\label{eq:local-mass}
 \sum_{j=1}^k\beta_1^{-j}=\frac1{\beta_2-1}.
\end{equation}
If $k=1$, this identity gives $\beta_2=\beta_1+1$.
Assume for a contradiction that $k\ge2$.

Since $S$ is forward invariant under $T_2$, Lemma~\ref{lem:reachability} shows that
the $T_2$-orbit of $s_2$ visits every point of $S$.

If $s_2$ lies on the periodic orbit, all of $S$ is a cycle.
By Lemma~\ref{lem:invariant-heights}, applied to the local equation
with coefficient $c_0$,
the values of $|d|$ decrease by a factor of $\beta_2$ from $s_2$ around
the cycle up to its last distinct point. Thus $s_2=x_1$, the unique
maximiser of $|d|$ on $S$. At the $T_2$-predecessor of $x_2$ in $S$,
the value of $|d|$ would be
\[
 \beta_2|d(x_2)|=c_0\beta_2\beta_1^{-2}
 >c_0\beta_1^{-1}=|d(x_1)|,
\]
which is impossible.
Hence $s_2$ lies in the preperiod and
$|d(s_2)|=c_0\beta_2^{-1}<|d(x_1)|$.
The point $x_1$ must therefore be the $T_2$-cycle entry:
every point of $S$ other than $s_2$ and the cycle entry has a unique
$T_2$-predecessor in $S$ with a larger value of $|d|$.
If $x_2\ne s_2$, then $x_2$ differs from both $s_2$ and the cycle entry $x_1$.
Its unique $T_2$-predecessor in $S$ would therefore have $|d|$ equal to $c_0\beta_2\beta_1^{-2}>|d(x_1)|$.
Consequently,
\[
 s_2=x_2,\qquad
 c_0\beta_2^{-1}=|d(x_2)|=c_0\beta_1^{-2},
 \qquad \beta_2=\beta_1^2.
\]

For $j\ge3$, at the unique $T_2$-predecessor of $x_j$ in $S$ the value
of $|d|$ is
\[
 \beta_2|d(x_j)|=c_0\beta_1^{-(j-2)}=|d(x_{j-2})|,
\]
so the predecessor is $x_{j-2}$.
The only points whose $T_2$-images remain undetermined are
$x_{k-1}$ and $x_k$.
Neither image can be $x_2$, which has no $T_2$-predecessor in $S$, or
any $x_j$ with $j\ge3$, whose unique $T_2$-predecessor in $S$ is already
determined. Thus
\begin{equation}\label{eq:pure-graph}
 \beta_2=\beta_1^2,\qquad
 T_2(x_j)=x_{j+2}\ (1\le j\le k-2),\qquad
 T_2(x_{k-1})=T_2(x_k)=x_1.
\end{equation}
Using $\beta_2=\beta_1^2$ in \eqref{eq:local-mass} gives
\[
 \frac{1-\beta_1^{-k}}{\beta_1-1}
 =\frac1{(\beta_1-1)(\beta_1+1)}.
\]
Thus $1-\beta_1^{-k}=(\beta_1+1)^{-1}$, and hence
\begin{equation}\label{eq:pure-polynomial}
 \beta_1^{k+1}=\beta_1+1.
\end{equation}
Figure~\ref{fig:two-map-orbits} shows the $k=5$ configuration in
\eqref{eq:pure-graph}: panel A gives the $T_1$-path and panel B the
$T_2$-orbit. The values of $|d|$ allow this configuration, but the
affine branch equations below rule it out.

\begin{figure}[!htbp]
\centering
\begin{tikzpicture}[x=1cm,y=1cm,orbit arrows,
 every node/.style={font=\small},point/.style={inner sep=3pt},
 first/.style={->,semithick,blue!65!black},
 second/.style={->,semithick,dashed,red!70!black}]
\node[anchor=west] at (-.5,.8) {\textbf{A}\quad $T_1$: solid arrows};
\node[point] (a1) at (0,0) {$x_1=s_1$};
\node[point] (a2) at (2,0) {$x_2$};
\node[point] (a3) at (4,0) {$x_3$};
\node[point] (a4) at (6,0) {$x_4$};
\node[point] (a5) at (8,0) {$x_5$};
\node[point] (out) at (10,0) {outside $S$};
\draw[first] (a1)--(a2);
\draw[first] (a2)--(a3);
\draw[first] (a3)--(a4);
\draw[first] (a4)--(a5);
\draw[first] (a5)--(out);
\node[anchor=west,font=\footnotesize] at (-.5,-.6)
 {$|d(x_j)|=c_0\beta_1^{-j}$; indices are fixed by this order.};
\node[anchor=west] at (-.5,-1.3) {\textbf{B}\quad $T_2$: dashed arrows};
\node[point] (b1) at (0,-2.5) {$x_1$};
\node[point] (b2) at (2,-2.5) {$x_2=s_2$};
\node[point] (b3) at (4,-2.5) {$x_3$};
\node[point] (b4) at (6,-2.5) {$x_4$};
\node[point] (b5) at (8,-2.5) {$x_5$};
\draw[second] (b1.north) to[out=35,in=145] (b3.north);
\draw[second] (b2.east) .. controls (3.2,-2.5) and (3.5,-3.6) .. (b4.south west);
\draw[second] (b3.north) to[out=35,in=145] (b5.north);
\draw[second] (b4.south) .. controls (5.5,-4.0) and (1.0,-4.0) .. (b1.south east);
\draw[second] (b5.south) .. controls (7.6,-4.75) and (0.1,-4.75) .. (b1.south west);
\node[anchor=west,font=\footnotesize] at (-.5,-4.55)
 {Within $S$, $x_2$ has no $T_2$-predecessor; $x_1$ has two: $x_4,x_5$.};
\end{tikzpicture}
\caption{A candidate orbit configuration for $k=5$.}
\label{fig:two-map-orbits}
\end{figure}
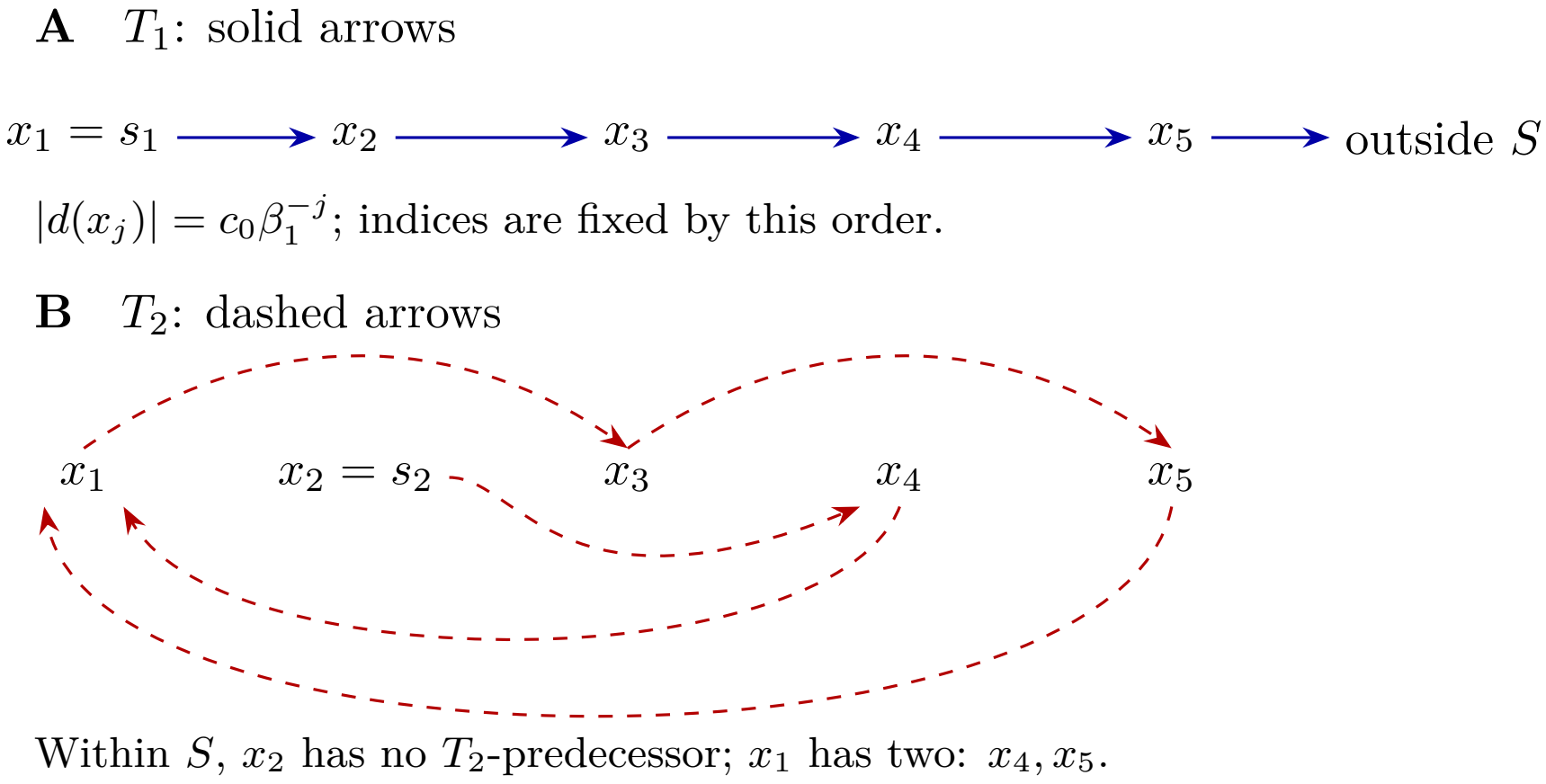

It remains to exclude \eqref{eq:pure-graph} using the affine branch equations.
The rational root theorem implies that $\beta_1$ is irrational.
Since $\beta_2=\beta_1^2$, squaring \eqref{eq:pure-polynomial} gives
$2\beta_1=\beta_2^{k+1}-\beta_2-1$; rationality of $\beta_2$
would therefore imply rationality of $\beta_1$.

We have $x_1=s_1$ and $x_2=s_2$.
To treat both jump sets with the same branch equations, set $y_j=x_j$
when $S=J^+$ and $y_j=1-x_j$ when $S=J^-$.
Then $y_j\in[0,1)$ in the first case and $y_j\in(0,1]$ in the second.
In either case $y_1>0$: when $S=J^+$, the equality $x_1=\alpha_1=0$
would make $x_1$ fixed under $T_1$, although its orbit leaves $S$;
when $S=J^-$, we have $x_1<1$.

For $S=J^+$, the translations are $\alpha_i=y_i$; for $S=J^-$,
$\alpha_i\equiv s_i-\beta_i\pmod1$, giving
\[
 1-T_i(x)\equiv\beta_i(1-x)+(1-s_i)\pmod1,
 \qquad i=1,2,
\]
where $1-s_i=y_i$. Thus in either coordinate the translations
are $y_1,y_2$ modulo integers.
There are integers $k_j$ such that
\begin{equation}\label{eq:pure-coordinate}
 y_{j+1}=\beta_1y_j+y_1-k_j,\qquad 1\le j<k.
\end{equation}
For the negative jump set, an image $x_{j+1}=0$ is represented by
$y_{j+1}=1$; the corresponding integer is
$k_j=\beta_1y_j+y_1-1$. Thus \eqref{eq:pure-coordinate} also holds
at this endpoint with the chosen real representatives.
For $1\le j\le k-2$, two iterations give
\[
 y_{j+2}=\beta_1^2y_j+(\beta_1+1)y_1-\beta_1k_j-k_{j+1}.
\]
On the other hand, $T_2(x_j)=x_{j+2}$ gives
$y_{j+2}-\beta_2y_j-y_2\in\mathbb Z$.
Using $\beta_2=\beta_1^2$ and $y_2=(\beta_1+1)y_1-k_1$, we obtain
$\beta_1k_j+k_{j+1}-k_1\in\mathbb Z$.
Since $k_1,k_{j+1}\in\mathbb Z$, this implies $\beta_1k_j\in\mathbb Z$.
The irrationality of $\beta_1$ and the integrality of $k_j$ therefore
give $k_j=0$ for $1\le j\le k-2$.
When $k=2$ the range is empty, and the formula below reduces to the
identity at $j=1$. Thus for every $k\ge2$,
\[
 y_j=y_1\frac{\beta_1^j-1}{\beta_1-1},\qquad 1\le j\le k-1.
\]
Since $T_2(x_{k-1})=x_1$ and $y_2=(\beta_1+1)y_1-k_1$ with
$k_1\in\mathbb Z$, we have
\[
 y_1\equiv\beta_2y_{k-1}+y_2
 \equiv\beta_2y_{k-1}+(\beta_1+1)y_1\pmod1.
\]
Subtracting $y_1$ gives
$\beta_2y_{k-1}+\beta_1y_1\in\mathbb Z$.
Substitute $\beta_2=\beta_1^2$ and the expression for $y_{k-1}$,
and then use \eqref{eq:pure-polynomial}, to obtain
\[
\begin{aligned}
 \beta_2y_{k-1}+\beta_1y_1
 &=y_1\frac{\beta_1^{k+1}-\beta_1^2+
                 \beta_1(\beta_1-1)}{\beta_1-1}\\
 &=y_1\frac{\beta_1^{k+1}-\beta_1}{\beta_1-1}
 =\frac{y_1}{\beta_1-1}.
\end{aligned}
\]
Since $y_1>0$, the integer $t:=y_1/(\beta_1-1)$ is positive,
and $y_{k-1}=t(\beta_1^{k-1}-1)$.
The last $T_1$-branch equation now gives
\[
\begin{aligned}
 y_k&=\beta_1y_{k-1}+y_1-k_{k-1}\\
    &=t(\beta_1^k-1)-k_{k-1}
     =\frac{t}{\beta_1}-k_{k-1},
\end{aligned}
\]
where the last equality again uses \eqref{eq:pure-polynomial}.
Finally, $T_2(x_{k-1})=T_2(x_k)$ implies
$\beta_2(x_k-x_{k-1})\in\mathbb Z$, and hence
$\beta_2(y_k-y_{k-1})\in\mathbb Z$ since
$y_k-y_{k-1}=\pm(x_k-x_{k-1})$. Thus
\[
\begin{aligned}
 \beta_2(y_k-y_{k-1})
 &=\beta_1^2\bigl(t/\beta_1-k_{k-1}-t(\beta_1^{k-1}-1)\bigr)\\
 &=\beta_2(t-k_{k-1})+t(\beta_1-\beta_1^{k+1})\\
 &=\beta_2(t-k_{k-1})-t\in\mathbb Z.
\end{aligned}
\]
Since $t,k_{k-1}\in\mathbb Z$ and $\beta_2$ is irrational,
$k_{k-1}=t$. Thus $y_k=t(\beta_1^{-1}-1)<0$, contradicting
$y_k\in[0,1]$ in either coordinate choice. Hence $k=1$, and
\eqref{eq:local-mass} gives $\beta_2=\beta_1+1$.
\end{proof}

\subsection{A lower bound for the larger slope}\label{subsec:terminal}
Suppose that $T_2$ preserves both $J^+$ and $J^-$. If the two $T_1$-orbits
each enter the opposite set at their first exit, the values of $|d|$
just before these exits give a lower bound for $\beta_2$.

\begin{lemma}\label{lem:terminal-height}
Suppose that $T_2(J^\pm)\subseteq J^\pm$. Under $T_1$, suppose the
orbit of $\alpha_1$ first leaves $J^+$ by entering $J^-$, and the orbit
of $\xi_1$ first leaves $J^-$ by entering $J^+$. Let $\eta$ and $\rho$ be the two values of
$|d|$ just before these exits, ordered so that $0<\eta\le\rho$. Then
$
 \rho\le(\beta_2-1)\eta.
$
In particular, $\beta_2\ge2$.
\end{lemma}
\begin{proof}
By \eqref{eq:mass-bound}, $\mathcal M=(\beta_2-1)^{-1}$.
Write $x_1,\ldots,x_m$ for the $T_1$-orbit segment with $|d(x_m)|=\eta$.
Thus $x_j=a_{1,j}$ on the positive path and $x_j=b_{1,j}$ on the
negative path. By \eqref{eq:escaping-height},
\[
 |d(x_1)|>\cdots>|d(x_m)|=\eta.
\]
The last point of the other segment maps to some $x_\ell$ and contributes
a jump of magnitude $\rho$.

Apply \eqref{eq:defect} to $T_1$ with $S=\{x_1,\ldots,x_m\}$.
The two sums on the right are $\eta$ and $\rho$, respectively. Hence
\begin{equation}\label{eq:terminal-sum}
 \eta+\rho
 =1-(\beta_1-1)\mathcal M
 =\frac{\beta_2-\beta_1}{\beta_2-1}.
\end{equation}
Put $D=\{x_\ell,\ldots,x_m\}$ and $u=\beta_1^{1-\ell}\le1$.
Under $T_1$ the only opposite-sign contribution to the chosen path
occurs at $x_\ell$. Thus $|d(x_j)|=\beta_1^{-j}$ for $j<\ell$ and
$\beta_1|d(x_\ell)|=u-\rho$. Here $u$ is the endpoint term $1$ if
$\ell=1$, and $u=|d(x_{\ell-1})|$ otherwise.

Under $T_2$ both sign sets are forward invariant, so there is no
opposite-sign cancellation. Let $s_2$ be the endpoint image of $T_2$ in the
chosen set. Its $T_2$-orbit visits the whole set by Lemma~\ref{lem:reachability}.
If $s_2\in D$, its endpoint term gives $\beta_2|d(x_\ell)|\ge1\ge u$,
since $|d(x_\ell)|$ is maximal on $D$. Otherwise the orbit starts outside
$D$ and eventually enters $D$; take its first edge $y\mapsto z$ with
$y\notin D$ and $z\in D$.
Then $y$ is among $x_1,\ldots,x_{\ell-1}$, and the balance equation
at $z$ gives
\[
 \beta_2|d(x_\ell)|\ge\beta_2|d(z)|\ge |d(y)|\ge u.
\]
This also covers $\ell=m$. If $m=\ell=1$, then $s_2\in D$ and the
endpoint term applies.
It follows that $\rho=u-\beta_1|d(x_\ell)|\le(1-\beta_1/\beta_2)u$, and hence
\begin{equation}\label{eq:terminal-bound}
 \rho\le\frac{\beta_2-\beta_1}{\beta_2}.
\end{equation}
Combining \eqref{eq:terminal-bound} with \eqref{eq:terminal-sum} gives
\[
 \rho\le\frac{\beta_2-1}{\beta_2}(\eta+\rho),
 \qquad \rho\le(\beta_2-1)\eta.
\]
Since $0<\eta\le\rho$, we conclude that $\beta_2\ge2$.
\end{proof}

\subsection{Endpoint recovery and two-point jump sets}\label{subsec:recovery-proof}
\begin{proof}[Proof of Proposition~\ref{prop:recovery}]
We group the remaining entries of Table~\ref{tab:recovery-cases}
according as neither, one or both of $J^+$ and $J^-$ are forward
invariant under $T_2$.

\emph{Case 1: neither $J^+$ nor $J^-$ is forward invariant under $T_2$.}
By the contrapositives of \eqref{eq:cross-invariance} and its
sign-reversed counterpart, neither is forward invariant under $T_1$.
Applying Lemma~\ref{lem:common-path} to $J^+$ and to $J^-$ gives
$J^+=\{\alpha_1\}=\{\alpha_2\}$ and $J^-=\{\xi_1\}=\{\xi_2\}$.

\emph{Case 2: exactly one of $J^+$ and $J^-$ is forward invariant under $T_2$.}
Let $S$ be the set preserved by $T_2$ and $S'$ the other set.
By \eqref{eq:cross-invariance} (in either sign) and
Lemma~\ref{lem:crossed-invariance}, $T_1$ preserves neither set.
Lemma~\ref{lem:common-path} gives $S'=\{z\}$.
Under $T_2$ the point $z$ has neither a same-sign predecessor nor a
contribution from $S$. Its balance equation gives
$\mathcal M=|d(z)|=\beta_2^{-1}$.

Suppose that $\#S\ge2$. Neither map preserves $S'=\{z\}$, so
$T_i(z)\ne z$ for $i=1,2$. Lemma~\ref{lem:singleton}
gives $T_i(z)=s_i$, the corresponding endpoint image of $T_i$ in $S$.
For each $i$, the only opposite-sign contribution occurs at $s_i$, so
\[
 \beta_i|d(x)|=(1-\mathcal M)\Ind_{\{x=s_i\}}
       +\sum_{y\in S,\,T_i(y)=x}|d(y)|,\qquad x\in S,\quad i=1,2.
\]
The common coefficient is $1-\beta_2^{-1}>0$.
Lemma~\ref{lem:local-pure} now gives $\#S=1$, a contradiction.
Both sign sets are therefore singletons, giving the desired equalities.

\emph{Case 3: both $J^+$ and $J^-$ are forward invariant under $T_2$.}
Here $\mathcal M=(\beta_2-1)^{-1}$, so
\eqref{eq:smaller-not-invariant} excludes the possibility that both sets
are forward invariant under $T_1$.

\emph{Case 3(a): exactly one of $J^+$ and $J^-$ is forward invariant under $T_1$.}
Let $S$ be the set not preserved by $T_1$ and let $s_i$ be the endpoint
image of $T_i$ in $S$. The other set
$J\setminus S$ is forward invariant under both maps, so neither
balance equation on $S$ has an opposite-sign contribution.
Lemma~\ref{lem:local-pure}, with $c_0=1$, shows that $S$ is a singleton
and that $\beta_2=\beta_1+1$. Both $s_1$ and $s_2$ lie in $S$, so $s_1=s_2$.
The congruences $\xi_i-\alpha_i\equiv\beta_i\pmod 1$ and the integer slope
difference give $\xi_2-\xi_1\equiv\alpha_2-\alpha_1\pmod 1$. As the
endpoint images lie in $[0,1)$, equality of one pair implies equality of the other.

\emph{Case 3(b): both $T_1$-orbits leave their respective sets, one at a point outside $J$.}
Let $x$ be the last point before this exit and $z=T_1(x)\notin J$.
At $z$ the balance equation has zero left-hand side and no endpoint term.
Thus $d(x)$ must be cancelled by a contribution of the opposite sign.
Only the last point of the other segment can contribute, so both
segments have the same image $z$ at their first exit. Neither
receives an opposite-sign contribution.
Each of $J^+$ and $J^-$ then satisfies the hypotheses of
Lemma~\ref{lem:local-pure} with $c_0=1$,
so each is a singleton and the endpoint images agree.

\emph{Case 3(c): each $T_1$-orbit enters the other jump set at its first exit.}
Lemma~\ref{lem:terminal-height} gives $\beta_2\ge2$, hence $\beta_2>2$
by non-integrality. For either endpoint image $x$ of $T_2$,
\eqref{eq:source-bound} gives \mbox{$|d(x)|\ge(1-\beta_2^{-1})\mathcal M>\mathcal M/2$}.
The sum of $|d|$ over the other points of the same sign is less than
$\mathcal M/2$, so $x$ uniquely maximises $|d|$ on its sign set.
Along each $T_1$-segment, $|d|$ decreases strictly from $\alpha_1$ or
$\xi_1$ by \eqref{eq:escaping-height}. Hence $\alpha_1=\alpha_2=\alpha$ and
$\xi_1=\xi_2=\xi$.
\end{proof}

\begin{corollary}\label{cor:integer-gap}
If two systems with distinct non-integer slopes $1<\beta_1<\beta_2$ have
the same invariant measure, then
\[
 \beta_2-\beta_1\in\{1,2\},\qquad \beta_2>2.
\]
In particular, two distinct slopes in $(1,2)$ cannot give the same
invariant measure for any choice of translations.
\end{corollary}
\begin{proof}
Put $q_i=\lfloor\beta_i+\alpha_i\rfloor$.
Since $\beta_i=q_i+\xi_i-\alpha_i$, Proposition~\ref{prop:recovery} shows
that $\Delta:=\beta_2-\beta_1=q_2-q_1$ is a positive integer.
The two balance equations have identical endpoint terms. Subtracting
them gives
\begin{equation}\label{eq:subtract}
 \Delta d(z)
 =\sum_{y\in J,\,T_2(y)=z}d(y)
  -\sum_{y\in J,\,T_1(y)=z}d(y).
\end{equation}
By the triangle inequality and \eqref{eq:contraction} for each map,
\eqref{eq:subtract} gives $\Delta\|d\|_1\le2\|d\|_1$. Since $d\ne0$
and $\Delta$ is a positive integer, $\Delta\in\{1,2\}$ and
$\beta_2\ge\beta_1+1>2$.
\end{proof}

\begin{proposition}\label{prop:two-jumps}
Under the hypotheses of Proposition~\ref{prop:recovery}, let $\alpha$
and $\xi$ denote the common endpoint images. Then
$J^+=\{\alpha\}$ and $J^-=\{\xi\}$.
\end{proposition}
\begin{proof}
Both sign sets are singletons in Cases 1, 2 and 3(b) of the proof of
Proposition~\ref{prop:recovery}. It remains to consider Cases 3(a)
and 3(c). Write $\Delta=\beta_2-\beta_1$.

In Case 3(a), the set that $T_1$ does not preserve is a singleton and
$\Delta=1$. The common translation therefore gives
\begin{equation}\label{eq:gap-one}
 T_2(x)=\{T_1(x)+x\},\qquad x\in I.
\end{equation}
If this singleton is $J^-=\{\xi\}$, then $T_2(\xi)=\xi$.
Since $J^+$ is forward invariant under $T_1$, Lemma~\ref{lem:singleton}
gives $T_1(\xi)=\alpha$. Thus $\xi=\{\alpha+\xi\}$ by
\eqref{eq:gap-one}, so $\alpha=0$. Now $T_1(0)=0$ and
Lemma~\ref{lem:reachability} gives $J^+=\{0\}$.
If instead it is $J^+=\{\alpha\}$, then $T_2(\alpha)=\alpha$
and Lemma~\ref{lem:singleton} gives $T_1(\alpha)=\xi$.
Thus $\alpha=\{\xi+\alpha\}$, so $\xi=0$. But then
$T_1(\xi)=\alpha\notin J^-$, contrary to the forward invariance of
$J^-$ under $T_1$. This excludes the second orientation.

In Case 3(c), take $\eta,\rho$ as in Lemma~\ref{lem:terminal-height}. By \eqref{eq:terminal-sum} and
$\mathcal M=(\beta_2-1)^{-1}$,
\begin{equation}\label{eq:terminal-integer}
 \eta+\rho=\Delta\mathcal M.
\end{equation}
By Corollary~\ref{cor:integer-gap}, $\Delta\in\{1,2\}$. If $\Delta=1$,
neither set can be a singleton, since one of $\eta,\rho$ would equal
$\mathcal M$ and the other is positive. On each $T_1$-segment
$x_1,\ldots,x_m$ we would then have $m\ge2$ and
\[
 \mathcal M\ge |d(x_{m-1})|+|d(x_m)|
 \ge(\beta_1+1)|d(x_m)|.
\]
This would give $\eta+\rho\le 2\mathcal M/(\beta_1+1)<\mathcal M$,
contradicting \eqref{eq:terminal-integer}. Hence $\Delta=2$.
Since $\eta,\rho\le\mathcal M$, \eqref{eq:terminal-integer} gives
$\eta=\rho=\mathcal M$. Since $\sum_{z\in J^+}|d(z)|=\sum_{z\in J^-}|d(z)|=\mathcal M$,
each sum consists of a single term. Thus both sets are singletons.
\end{proof}

For example, the pair with slopes $\sqrt2,\sqrt2+1$ in
Example~\ref{ex:triple} belongs to Case 1: the smaller map swaps the
two endpoint images, while the larger map sends both to $0\notin J$.

\section{Parameter classification}\label{sec:classification}

By Corollary~\ref{cor:integer-gap} and Proposition~\ref{prop:two-jumps},
a non-trivial coincidence has a slope gap of $1$ or $2$ and jump set
$\{\alpha,\xi\}$. We determine the images of $\alpha$ and $\xi$ under each map,
then derive the parameters in Theorem~\ref{thm:parameters}.

\subsection{Structure of coincidence classes}\label{subsec:two-point}

\begin{lemma}\label{lem:smf}
Suppose that a system has jump set $\{\alpha,\xi\}$, where $d(\alpha)=c=-d(\xi)>0$.
Then it has exactly one of the three endpoint configurations in
Table~\ref{tab:configurations}.
Conversely, each configuration gives precisely these two jumps, with $c$ as in the table.
\end{lemma}

\begin{table}[!htbp]
\caption{Endpoint types and slopes.}
\label{tab:configurations}
\centering
\renewcommand{\arraystretch}{1.2}
\setlength{\tabcolsep}{8pt}
\begin{tabular}{cccc}
\toprule
Type & $(T(\alpha),T(\xi))$ & $c=d(\alpha)$ & Slope for a given $c$\\\midrule
$\mathrm S$ & $(\xi,\alpha)$ & $(\beta+1)^{-1}$ & $c^{-1}-1$\\
$\mathrm M$ & $(y,y),\quad y=T(\alpha)$ & $\beta^{-1}$ & $c^{-1}$\\
$\mathrm F$ & $(\alpha,\xi)$ & $(\beta-1)^{-1}$ & $c^{-1}+1$\\\bottomrule
\end{tabular}
\end{table}
\begin{proof}
Identify $d$ with the signed atomic measure $\sum_z d(z)\delta_z$.
For $d=c(\delta_\alpha-\delta_\xi)$, the balance equation becomes
\begin{equation}\label{eq:two-atom}
 T_*d=(\beta-c^{-1})d.
\end{equation}
Since $T_*d=c(\delta_{T(\alpha)}-\delta_{T(\xi)})$, proportionality
to $d$ forces $T_*d\in\{-d,0,d\}$, corresponding respectively to S,
M and F, and gives the values of $c$ in Table~\ref{tab:configurations}.
Conversely, each configuration with the indicated value of $c$ satisfies
\eqref{eq:two-atom}, hence \eqref{eq:balance}; uniqueness in
Proposition~\ref{prop:balance} identifies this candidate with the
actual jump function.
Equation~\eqref{eq:jump-cdf} gives
\[
 H=1+c\bigl(\Ind_{[0,\xi)}-\Ind_{[0,\alpha)}\bigr),
 \qquad K=1+c(\xi-\alpha).
\]
The corresponding probability density is $h=H/K$.
\end{proof}

\begin{proof}[Proof of Theorem~\ref{thm:structure}]
For equal slopes the necessity follows from Proposition~\ref{prop:fixed}.
For distinct slopes, the endpoint images agree by Proposition~\ref{prop:recovery}.
By Proposition~\ref{prop:two-jumps} and Lemma~\ref{lem:smf}, the
common value $c=d(\alpha)$ allows only three consecutive candidate slopes,
of types $\mathrm S$, $\mathrm M$ and $\mathrm F$ in that order.
Thus a difference of $1$ gives an $\mathrm S$--$\mathrm M$ or an $\mathrm M$--$\mathrm F$ pair, while a difference of $2$ gives an $\mathrm S$--$\mathrm F$ pair.

For sufficiency, the common translation and the integer difference between the slopes imply that $\xi$ is the same for both systems.
In each pair Table~\ref{tab:configurations} gives the same value of $c$,
so Lemma~\ref{lem:smf} gives identical densities.

Consider an $\mathrm S$--$\mathrm F$ pair, so $\beta_2=\beta_1+2$.
The type $\mathrm S$ condition excludes $\alpha=0$.
The type $\mathrm F$ condition excludes $\xi=0$, since this would give $T_2(\xi)=\alpha\ne\xi$.
The two configurations give
\[
 (\beta_1+1)\alpha-\xi\in\mathbb Z,
 \qquad \beta_2\alpha\in\mathbb Z.
\]
Subtracting yields $\alpha+\xi\in\mathbb Z$.
Since $0<\alpha,\xi<1$, we have $\alpha+\xi=1$.
The map $T_1$ interchanges $\alpha$ and $\xi$, so for the intermediate slope we have
\[
 T_{\beta_1+1,\alpha}(x)=\{T_1(x)+x\}=\{\alpha+\xi\}=0
 \qquad (x\in\{\alpha,\xi\}).
\]
This system is therefore of type $\mathrm M$ and has the same density.
Finally, Lemma~\ref{lem:smf} permits at most three slopes, and Proposition~\ref{prop:fixed} permits at most one translation for each slope.
Every non-trivial coincidence class consequently contains exactly two or three systems.
\end{proof}

\subsection{Parametrisation by the matching member}\label{subsec:integer-parameters}
Every non-trivial class contains a type M member by
Theorem~\ref{thm:structure}, including the intermediate map for an
S--F pair. In this subsection, write $\beta$ for the slope of this type M
member. By Lemma~\ref{lem:smf}, $\beta=c^{-1}$. Within a given
coincidence class, Proposition~\ref{prop:fixed} gives at most one
translation for each slope.

\begingroup\normalcolor
Take integers $q,p$ satisfying
\begin{equation}\label{eq:m-parameters}
 q\ge1,\qquad p\ne0,\qquad 2-q\le p\le q.
\end{equation}
Let $\beta=(q+\sqrt{q^2+4p})/2$ be the larger root of $X^2-qX-p=0$.
Choose $\alpha\in[0,1)$ such that $\lfloor\beta+\alpha\rfloor=q$.
\par\endgroup

\begin{theorem}\label{thm:parameters}
\normalcolor
For these parameters, $\beta>1$ is non-integer and $T_{\beta,\alpha}$ has
type M. Its only possible partners are $T_{\beta-1,\alpha}$ of type S and
$T_{\beta+1,\alpha}$ of type F, with
\begin{align}
 \text{an S partner exists}
 &\quad\Longleftrightarrow\quad \beta>2 \text{ and }
       (\beta-1)(1-\alpha)\in\mathbb Z, \label{eq:s-selection}\\
 \text{an F partner exists}
 &\quad\Longleftrightarrow\quad (\beta+1)\alpha\in\mathbb Z.
       \label{eq:f-selection}
\end{align}
Every non-trivial coincidence class arises from a unique triple $(q,p,\alpha)$
in this way.
\end{theorem}
\begin{proof}
For the type M member of a non-trivial class, put
$q=\lfloor\beta+\alpha\rfloor\ge1$.
Since $\xi=\beta+\alpha-q$, the matching relation implies
\[
 p:=\beta(\xi-\alpha)=\beta^2-q\beta\in\mathbb Z.
\]
The two endpoint images are distinct, so $p\ne0$.
Since $\xi,\alpha\in[0,1)$, we have $q-1<\beta<q+1$.
The identities
\[
 q+p-1=(\beta-1)(\beta-q+1)>0,\qquad
 q+1-p=(\beta+1)(q+1-\beta)>0
\]
have integer left-hand sides. They give $p\ge2-q$ and $p\le q$.
The other root of $X^2-qX-p$ is $q-\beta=\alpha-\xi\in(-1,1)$;
thus $\beta>1$ is the larger root.

Conversely, let $q,p$ satisfy \eqref{eq:m-parameters}, and set
$f(X)=X^2-qX-p$. If $p>0$, then
$f(q)=-p<0<f(q+1)=q+1-p$, so its larger root lies in $(q,q+1)$.
If $p<0$, the stated range forces $q\ge3$, and
\[
 f(q-1)=1-q-p<0<f(q)=-p.
\]
The larger root then lies in $(q-1,q)$. In both cases $\beta>1$
is non-integer. Intersecting $q\le\beta+\alpha<q+1$
with $0\le\alpha<1$ gives the precise range of translations
\begin{equation}\label{eq:m-interval}
 \normalcolor
 \alpha\in
 \begin{cases}
 [0,q+1-\beta),&p>0,\\
 [q-\beta,1),&p<0.
 \end{cases}
\end{equation}
For these translations, $\xi=\beta+\alpha-q\in[0,1)$ and
\[
 \beta\xi+\alpha=p+(\beta+1)\alpha.
\]
Taking fractional parts proves
\begin{equation}\label{eq:m-image}
 T_{\beta,\alpha}(\alpha)=T_{\beta,\alpha}(\xi)
 =y:=\{(\beta+1)\alpha\}.
\end{equation}
When $p<0$ and $\alpha=q-\beta$, we use the representative $\xi=0$
as in Section~\ref{subsec:densities}.
The endpoint images are distinct because $\xi-\alpha=p/\beta\ne0$.

The slopes $\beta-1$ and $\beta+1$, when greater than $1$, have the same
endpoint images $\alpha,\xi$ as the type M member. Indeed, the integer
parts of $(\beta-1)+\alpha$ and $(\beta+1)+\alpha$ are $q-1$ and $q+1$,
respectively. Subtracting the actual arguments of the fractional
parts in \eqref{eq:m-image} gives
\[
 T_{\beta-1,\alpha}(\alpha)=\{y-\alpha\},\qquad
 T_{\beta-1,\alpha}(\xi)=\{y-\xi\}.
\]
These images equal $\xi,\alpha$, respectively, if and only if
$y=\{\alpha+\xi\}$. This is equivalent to the integrality of
\[
 (\beta+1)\alpha-(\alpha+\xi)
 =q-1-(\beta-1)(1-\alpha),
\]
which proves \eqref{eq:s-selection}, including $\beta>2$ to ensure
$\beta-1>1$. Similarly,
\[
 T_{\beta+1,\alpha}(\alpha)=\{y+\alpha\},\qquad
 T_{\beta+1,\alpha}(\xi)=\{y+\xi\}.
\]
Both endpoint images are fixed if and only if $y=0$, equivalently
\eqref{eq:f-selection}. Thus each permitted addition has the same
endpoint images and the same value $c=1/\beta$,
by Lemma~\ref{lem:smf}, and hence the same measure.

If any further system shares this measure, Proposition~\ref{prop:fixed}
and Theorem~\ref{thm:structure} give the same translation and
ordered endpoint images. Lemma~\ref{lem:smf} restricts its slope to
$\beta-1,\beta,\beta+1$, with the corresponding types S, M, F. The two
conditions above are therefore also necessary. If neither holds,
the M system has no partner. Uniqueness of the parametrisation
follows from uniqueness of the M member and the definitions of
$q$ and $p$.

For the M member, Lemma~\ref{lem:smf} gives
\[
 H(x)=1+\beta^{-1}\bigl(\Ind_{[0,\xi)}(x)-\Ind_{[0,\alpha)}(x)\bigr),
 \qquad
 K=1+\frac{\xi-\alpha}{\beta}=\frac{2\beta-q}{\beta}.
\]
Normalising gives the common probability density
\begin{equation}\label{eq:common-density}
 \normalcolor
 h(x)=\frac{\beta+\Ind_{[0,\xi)}(x)-\Ind_{[0,\alpha)}(x)}{2\beta-q}.
\end{equation}
Its denominator is $2\beta-q=\sqrt{q^2+4p}>0$, and its numerator
is at least $\beta-1>0$. The integral of the numerator is
$\beta+\xi-\alpha=2\beta-q$, so $\int_Ih=1$.
The jumps of $H$ at $\alpha$ and $\xi$ are $1/\beta$ and $-1/\beta$,
respectively. The corresponding jumps of $h$ are $1/(2\beta-q)$ and
$-1/(2\beta-q)$.
\end{proof}

For each sign of $p$, the selection conditions give the following
translations in \eqref{eq:m-interval}.

\begin{corollary}\label{cor:translation-ranges}
For fixed $q,p$ in \eqref{eq:m-parameters} and the corresponding slope $\beta$, the permitted S
and F members are obtained at exactly the following translations:
\begin{align*}
 p>0:\quad&
 \begin{cases}
 \mathrm S:\ \alpha=1-\dfrac{k}{\beta-1},&p\le k\le q-1,\\[3pt]
 \mathrm F:\ \alpha=\dfrac{j}{\beta+1},&0\le j\le q-p;
 \end{cases}\\
 p<0:\quad&
 \begin{cases}
 \mathrm S:\ \alpha=1-\dfrac{k}{\beta-1},&1\le k\le q+p-1,\\[3pt]
 \mathrm F:\ \alpha=\dfrac{j}{\beta+1},&1-p\le j\le q.
 \end{cases}
\end{align*}
Here $k,j$ are integers. An empty integer range contributes no
member. The S ranges imply $\beta>2$.
\end{corollary}
\begin{proof}
For an S member, put $k=(\beta-1)(1-\alpha)>0$.
If $p>0$, the bounds $0\le\alpha<q+1-\beta$ give
\[
 (\beta-1)(\beta-q)<k\le \beta-1.
\]
Since $(\beta-1)(\beta-q)=p-(\beta-q)\in(p-1,p)$ and
$\beta-1\in(q-1,q)$, these are exactly $p\le k\le q-1$.
This range can be non-empty only if $q\ge2$, whence $\beta>2$.
If $p<0$, the bounds $q-\beta\le\alpha<1$ instead give
\[
 0<k\le(\beta-1)(\beta-q+1)=q+p-1,
\]
and $\beta>q-1\ge2$.
For an F member, put $j=(\beta+1)\alpha$.
If $p>0$, the translation interval gives
\[
 0\le j<(\beta+1)(q+1-\beta)=q+1-p,
\]
equivalently $0\le j\le q-p$.
If $p<0$, it gives
\[
 (\beta+1)(q-\beta)\le j<\beta+1.
\]
The lower endpoint equals $-p+q-\beta\in(-p,1-p)$, while
$\beta+1\in(q,q+1)$. Thus $1-p\le j\le q$.
All these interval calculations are reversible.
\end{proof}

\begin{corollary}\label{cor:triple}
For fixed $q,p$ in \eqref{eq:m-parameters}, a three-member class
exists if and only if $q-p$ is odd. Its translation is unique and is
\[
 \alpha=\frac{q+1-\beta}{2},\qquad
 k=\frac{q+p-1}{2},\qquad j=\frac{q-p+1}{2}.
\]
The class consists of the slopes $\beta-1,\beta,\beta+1$, and
$\alpha+\xi=1$.
\end{corollary}
\begin{proof}
Let $y=\{(\beta+1)\alpha\}$ be the common image in \eqref{eq:m-image}.
By the selection criteria in Theorem~\ref{thm:parameters}, the S and F
members are both present precisely when $\beta>2$ and $y=0=\{\alpha+\xi\}$.
The distinct points $\alpha,\xi\in[0,1)$ can have integer sum only if
$\alpha+\xi=1$. Since $\xi=\beta+\alpha-q$, this gives the unique candidate
$\alpha=(q+1-\beta)/2$. At this translation, $\beta^2=q\beta+p$ gives
\[
 j=(\beta+1)\alpha=\frac{q-p+1}{2},\qquad
 k=(\beta-1)(1-\alpha)=\frac{q+p-1}{2}.
\]
In particular, $y=\{j\}$ vanishes only if $q-p$ is odd.

Conversely, suppose $q-p$ is odd. The candidate translation is the
midpoint of the corresponding interval in \eqref{eq:m-interval}, and
both $j$ and $k$ above are integers. If $p>0$, oddness gives
$q\ge p+1\ge2$, so $\beta>q\ge2$. If $p<0$, then $q\ge3$ and
$\beta>q-1\ge2$. Thus \eqref{eq:s-selection} and \eqref{eq:f-selection}
both hold, giving the asserted triple.
\end{proof}

At the midpoint $\alpha=(q+1-\beta)/2$, we have $\alpha+\xi=1$ and
$y=\{(q+1-p)/2\}$. If $q-p$ is even, then $y=1/2$ and neither
selection holds.

\begin{example}\label{ex:mf-negative-p}
Take $q=3$, $p=-1$, so $\beta=(3+\sqrt5)/2$, and choose
$\alpha=2/(\beta+1)$ from the F range. Then
\[
 \xi=\alpha-\frac{1}{\beta}=\frac{\beta-1}{\beta(\beta+1)},\qquad
 \beta\xi+\alpha=1,
\]
and $0<\xi<\alpha<1$.
The slopes $\beta,\beta+1$ form an M--F pair.
By \eqref{eq:common-density}, their common density is
\[
 h(x)=\frac{\beta-\Ind_{[\xi,\alpha)}(x)}{2\beta-3}.
\]
Since $q-p=4$ is even, the class has exactly two members.
\end{example}

\begin{example}\label{ex:critical-endpoint}
Keep the same matching slope $\beta=(3+\sqrt5)/2$, but take the lower
endpoint $\alpha=3-\beta$ of the translation interval. The partner now
has slope $\beta-1$. Indeed, $\xi=0$ and
\[
 (\beta-1)(1-\alpha)=1,\qquad
 (\beta+1)\alpha=1+\alpha.
\]
Thus the slopes $\beta_1=\beta-1=(1+\sqrt5)/2$ and $\beta_2=\beta$
form an S--M pair:
\[
 T_{\beta_1,\alpha}(\alpha)=0,\quad
 T_{\beta_1,\alpha}(0)=\alpha,\qquad
 T_{\beta_2,\alpha}(\alpha)=T_{\beta_2,\alpha}(0)=\alpha.
\]
Their common probability density is
\[
 h(x)=\frac{\beta-\Ind_{[0,\alpha)}(x)}{2\beta-3}.
\]
Here the negative jump is the circle jump at $0$, and
$T_{\beta_2,\alpha}$ has type M under the representative convention
$\xi=0$ of Section~\ref{subsec:densities}.
\end{example}

More generally, when $p<0$ and $\alpha=q-\beta$, we have $\xi=0$,
$(\beta-1)(1-\alpha)=q+p-1$, and
$(\beta+1)\alpha=-p+\alpha$. Since $0<\alpha<1$, only the S
selection holds. Thus the included lower boundary always gives
an S--M pair.
For $\alpha=0$, only the F selection is possible, and the
conditions reduce to $1\le p\le q$ and $\beta^2-q\beta-p=0$.
This recovers the classical classification
\cite{BrownYin1999,HuangWang2025}.

\begin{corollary}\label{cor:cross-two}
Let $1<\beta_1<2<\beta_2$ be non-integer and let
$\alpha_1,\alpha_2\in[0,1)$. Then
$\mu_{\beta_1,\alpha_1}=\mu_{\beta_2,\alpha_2}$ if and only if
$\alpha_1=\alpha_2=\alpha$ and $(\beta_1,\beta_2,\alpha)$ is
one of the four rows in Table~\ref{tab:mixed-list}, where
$\varphi=(1+\sqrt5)/2$.
\end{corollary}

\begin{table}[!htbp]
\caption{Coincidences with $1<\beta_1<2<\beta_2$.}
\label{tab:mixed-list}
\centering
\setlength{\tabcolsep}{14pt}
\renewcommand{\arraystretch}{1.2}
\begin{tabular}{ccc}
 \toprule
 $\beta_1$&$\beta_2$&$\alpha$\\\midrule
 $\sqrt2$&$1+\sqrt2$&$1-1/\sqrt2$\\[3pt]
 $\sqrt2$&$2+\sqrt2$&$1-1/\sqrt2$\\[3pt]
 $\varphi$&$\varphi+1$&$0$\\[3pt]
 $\varphi$&$\varphi+1$&$2-\varphi$\\\bottomrule
\end{tabular}
\end{table}

\begin{proof}
If the smaller system has type M, then $1<\beta<2$.
In the proof of Theorem~\ref{thm:parameters}, $p<0$ forces $q\ge3$
and $\beta>q-1\ge2$; hence $p>0$, and the root range forces $q=p=1$,
while the F range forces $\alpha=0$. This gives the third row.
Otherwise the smaller system has type S, so $2<\beta<3$.
For $p>0$, the root range gives $q=2$, and the S range
$p\le k\le1$ forces $p=k=1$. Hence $\beta=1+\sqrt2$ and
$\alpha=1-1/\sqrt2$; both the M and F members are present,
giving the first two rows. For $p<0$, the root range gives
$q=3$, whence $p=-1$ and $k=1$. This gives the fourth row,
with no F member by Corollary~\ref{cor:triple}.
The converse follows from the same selections.
\end{proof}

\begin{proof}[Proof of Corollary~\ref{cor:arithmetic}]
The matching slope $\beta$ is a non-integer root of a monic quadratic
with integer coefficients, hence a quadratic irrational. The
other slopes differ from $\beta$ by integers. For an S selection,
$\alpha=1-k/(\beta-1)$ with $k\ge1$, so $\alpha\in\mathbb Q(\beta)$
is irrational, since $\beta=1+k/(1-\alpha)$. For an F selection,
$\alpha=j/(\beta+1)$; either $j=0$ and $\alpha=0$, or
$\beta=j/\alpha-1$ again excludes rational $\alpha$.
Finally, the finite integer ranges in
Corollary~\ref{cor:translation-ranges} index all non-trivial
classes, each with at most three members. This proves countability.
Taking $p=1$ and $j=0$ for each $q\ge1$ gives non-trivial classes at
$\alpha=0$ with distinct matching slopes $\beta\in(q,q+1)$.
\end{proof}
\section*{Acknowledgements}
Yiming Ding was supported by the National Natural Science Foundation
of China (No.~12271418).
Yun Sun was supported by the National Natural Science Foundation of China
(No.~12601157).

\section*{Statements and declarations}
The authors declare no conflict of interest.
No datasets were generated or analyzed in this study. The authors independently developed the proofs and wrote the first draft.
The authors used OpenAI tools to polish the English and generate the TikZ code
for Figure~\ref{fig:two-map-orbits}. All authors verified the manuscript
and take full responsibility for its content.

\end{document}